\documentclass[11pt,reqno]{amsart}

\usepackage[a4paper,margin=0.80in]{geometry}
\usepackage{amsmath,amssymb,amsthm,mathtools,bm,microtype,mathrsfs}
\usepackage{enumitem}
\usepackage{titlesec}
\usepackage[hidelinks]{hyperref}
\usepackage{graphicx}
\usepackage{subcaption}

\setlist{nosep,leftmargin=1.4em}

\titleformat{\section}{\large\bfseries}{\thesection}{0.5em}{}
\titleformat{\subsection}{\normalsize\bfseries}{\thesubsection}{0.5em}{}
\titlespacing*{\section}{0pt}{7pt plus 1pt minus 1pt}{3pt}
\titlespacing*{\subsection}{0pt}{5pt plus 1pt minus 1pt}{2pt}

\newtheorem{theorem}{Theorem}[section]
\newtheorem{lemma}[theorem]{Lemma}

\theoremstyle{remark}
\newtheorem{remark}[theorem]{Remark}

\newcommand{\R}{\mathbb R}
\newcommand{\RR}{\mathscr R}
\newcommand{\norm}[1]{\left\lVert#1\right\rVert}

\newcommand{\prodnorm}[1]{\left\lVert#1\right\rVert_{\times}}

\title{Continuous Two-Sided ParaDiag Convergence for Parabolic Optimal Control}

\author{Gobinda Garai}
\address{Institute of Mathematics, Czech Academy of Sciences, Prague, Czech Republic}
\email{garai@math.cas.cz}



\begin{document}


\begin{abstract}
We generalize the continuous head--tail ParaDiag coupling to the forward--backward optimality system of parabolic control by introducing an opposite tail--head condition for the adjoint. For the resulting two-sided iteration, we prove convergence by an endpoint energy argument and derive the exact modal convergence factor for each Laplacian eigenmode, revealing a sharper parameter dependence than the energy estimate. We also extend the convergence mechanism to a semilinear parabolic control problem under a diffusion-dominance condition and to a terminal tracking cost.
\end{abstract}

\maketitle

\section{Introduction}

Diagonalization-based parallel-in-time methods, exploit a modified temporal coupling so that the time operator can be diagonalized by Fourier-type transforms; see the overview \cite{GanderParaDiag}. For initial-value problems, the corresponding continuous iteration can be interpreted through a periodic-like head--tail condition and analyzed before time discretization \cite{GanderWu2019}. 
The ParaDiag framework has been successfully applied to a broad class of
time-dependent PDEs, either as a fixed-point iteration or as a preconditioner
for Krylov subspace methods such as GMRES. Applications include wave equations,
advection--diffusion and viscous Burgers equations, fourth-order evolution
equations such as the biharmonic heat and Cahn--Hilliard equations, and,
more recently, exponential-integrator-based formulations for parabolic PDEs;
see, for example,
\cite{LiuWu2020,WuZhou2021,GaraiMandal2024,GaraiChamakuri2026}.
Parabolic optimal control has a different temporal structure. Its first-order optimality conditions form a coupled forward state equation and backward adjoint equation, and the two variables therefore carry physical data at opposite ends of the time interval. Time-domain decomposition methods for such optimality systems have been studied in several forms \cite{Heinkenschloss2005,GanderKwokSalomon2020,GanderLu2024}.
For parabolic optimal control, diagonalization-based parallel-in-time methods have subsequently been developed predominantly at the fully discrete all-at-once level; see, for example, \cite{WuZhou2020,WuWangZhou2023,Bouillon2024,LinWu2024,FungHon2024,HonFungLin2026}.

The aim of the present work is different. We introduce the continuous
two-sided iteration underlying the two opposite temporal couplings:
the usual head--tail condition for the forward state is complemented by
a tail--head condition for the backward adjoint. We then establish
convergence directly at the continuous level, before applying any discretization.
This continuous viewpoint provides an energy interpretation of the
iteration and, through a Laplacian modal decomposition, an exact
mode-by-mode convergence factor. In this way, the analysis complements
the existing discrete ParaDiag theory.
Specifically, we impose
\begin{equation}
 y^k(0)=y_0+\alpha\bigl(y^k(T)-y^{k-1}(T)\bigr),
 \label{eq:couple-y}
\end{equation}
while for the backward adjoint we use
\begin{equation}
 q^k(T)=\alpha\bigl(q^k(0)-q^{k-1}(0)\bigr).
 \label{eq:couple-q}
\end{equation}
Thus information is wrapped from $T$ to $0$ for the state and from $0$ to $T$ for the adjoint. The current iterate appears on both sides, so each ParaDiag step is an implicit two-point waveform solve. We first prove a compact energy theorem in Section \ref{section2}, then derive an exact spatial modal convergence factor in Section \ref{section3}. The modal result is sharper than the energy bound. Finally, we show that the same energy mechanism survives for semilinear parabolic control under a single incremental coercivity assumption in Section \ref{section4} and extended to a terminal tracking cost in Section \ref{section5}.

\section{Linear heat control and energy convergence}\label{section2}

Let $\Omega\subset\R^d$ be a bounded domain with sufficiently regular boundary and set
$
 H=L^2(\Omega).
$
Throughout, $(\cdot,\cdot)$ denotes the $L^2(\Omega)$ inner product, 
$
 \norm{v}:=\norm{v}_{L^2(\Omega)}, \text{and}\;
 \prodnorm{\binom{v}{w}}^2:=\norm{v}^2+\norm{w}^2.
$
For a bounded operator $\mathcal T:H\times H\to H\times H$, we write
$
 \norm{\mathcal T}_{\mathcal L(H\times H)}
 :=
 \sup_{X\neq0}\frac{\prodnorm{\mathcal T X}}{\prodnorm{X}}.
$
Let $\nu>0$ be the diffusion coefficient. We consider the following control problem
\[
 \min_{y,u}\;
 \frac12\int_0^T\!\norm{y-y_d}^2\,dt
 +
 \frac{\gamma}{2}\int_0^T\!\norm{u}^2\,dt,
\]
subject to
\[
 y_t-\nu\Delta y=u+f,
 \qquad
 y=0\ \hbox{on }\partial\Omega,
 \qquad
 y(0)=y_0.
\]
This is the standard unconstrained distributed-control problem; see, for
example, \cite{Troeltzsch2010,HinzeEtAl2009}.
The first-order optimality system can be written as
\[
 y_t-\nu\Delta y+\gamma^{-1}p=f,
 \qquad
 -p_t-\nu\Delta p=y-y_d,
\qquad
 y(0)=y_0,
 \qquad
 p(T)=0,
\]
along with homogeneous Dirichlet boundary condition for both the equation.
For the convergence proof it is convenient to scale the
adjoint equation by taking
$
 q=\frac{p}{\sqrt\gamma},
 \beta=\frac1{\sqrt\gamma}.
$
Then the optimality system becomes
\begin{equation}
 y_t-\nu\Delta y+\beta q=f,
 \qquad
 -q_t-\nu\Delta q-\beta y=-\beta y_d,
 \label{eq:scaled-linear}
\end{equation}
with $y(0)=y_0$ and $q(T)=0$.
Next we describe the two-sided continuous ParaDiag iteration for the
above coupled system. 
Given $(y^{k-1},q^{k-1})$, the $k-$th two-sided ParaDiag waveform solves
\begin{equation}
 y_t^k-\nu\Delta y^k+\beta q^k=f,
 \qquad
 -q_t^k-\nu\Delta q^k-\beta y^k=-\beta y_d,
 \label{eq:iter-linear}
\end{equation}
together with \eqref{eq:couple-y}--\eqref{eq:couple-q}. Let $(y,q)$ be the exact solution and set the iteration error as 
$
 e^k=y^k-y,
 r^k=q^k-q.
$
Then we have the following error equations
\begin{equation}
 e_t^k-\nu\Delta e^k+\beta r^k=0,
 \qquad
 -r_t^k-\nu\Delta r^k-\beta e^k=0,
 \label{eq:linear-errors}
\end{equation}
and
\begin{equation}
 e^k(0)=\alpha\bigl(e^k(T)-e^{k-1}(T)\bigr),
 \qquad
 r^k(T)=\alpha\bigl(r^k(0)-r^{k-1}(0)\bigr).
 \label{eq:error-coupling}
\end{equation}
Let us define the incoming and outgoing endpoint errors
$
 X^k=(e^k(0), r^k(T))^{\top},
 Z^k=(e^k(T), r^k(0))^{\top}.
$
Then the equations \eqref{eq:error-coupling} can be read as single relation
$
 X^k=\alpha(Z^k-Z^{k-1}).
$

\begin{lemma}[Endpoint energy identity]
For every solution $(e,r)$ of \eqref{eq:linear-errors},
\begin{equation}
 \norm{e(T)}^2+\norm{r(0)}^2
 +2\nu\int_0^T\!\left(\norm{\nabla e}^2+\norm{\nabla r}^2\right)\,dt
 =
 \norm{e(0)}^2+\norm{r(T)}^2.
 \label{eq:energy-id}
\end{equation}
\end{lemma}

\begin{proof}
Take the $L^2(\Omega)$ inner product of the first equation in \eqref{eq:linear-errors} with $e$ and of the second with $r$. 
Adding gives
\[
 \frac12\frac d{dt}\bigl(\norm e^2-\norm r^2\bigr)
 +
 \nu\norm{\nabla e}^2+\nu\norm{\nabla r}^2
 =0.
\]
Integration over $(0,T)$ yields \eqref{eq:energy-id}.
\end{proof}

It is convenient to package one homogeneous forward--backward solve into the endpoint map
\begin{equation}
 \RR:H\times H\to H\times H,
 \qquad
 \RR\binom{\xi}{\eta}
 =
 \binom{e(T;\xi,\eta)}{r(0;\xi,\eta)},
 \label{eq:R-def-short}
\end{equation}
where $(e(\cdot;\xi,\eta),r(\cdot;\xi,\eta))$ denotes the unique solution of the homogeneous system \eqref{eq:linear-errors} with
$
 e(0)=\xi,
 r(T)=\eta.
$
It is clear from \eqref{eq:energy-id},
$
 \prodnorm{\RR X}\le \prodnorm{X} \forall X\in H\times H,
$
and therefore
$
 \norm{\RR}_{\mathcal L(H\times H)}\le1.
$
Using this endpoint map we have,
$Z^k=\RR X^k$. Hence, using $Z^k=\RR X^k$ on the error relation $
 X^k=\alpha(Z^k-Z^{k-1})
$ we get
\begin{equation}
 (I-\alpha\RR)X^k=-\alpha\RR X^{k-1}.
 \label{eq:operator-iter-short}
\end{equation}

\begin{theorem}[Uniform energy convergence]
If $|\alpha|<1/2$, then
\begin{equation}
 \prodnorm{X^k}
 \le
 \rho_\alpha\,\prodnorm{X^{k-1}},
 \qquad
 \rho_\alpha:=\frac{|\alpha|}{1-|\alpha|}<1,
 \label{eq:energy-contraction}
\end{equation}
 and hence
$
 \prodnorm{X^k}\le \rho_\alpha^{\,k}\prodnorm{X^0}.
$
Moreover,
$
 \prodnorm{Z^k}\le \rho_\alpha^{\,k} \prodnorm{X^0},
$
and
\begin{equation}
 2\nu\int_0^T\!
 \left(\norm{\nabla e^k}^2+\norm{\nabla r^k}^2\right)\,dt
 \le
 \rho_\alpha^{\,2k}\prodnorm{X^0}^2.
 \label{eq:wave-energy}
\end{equation}
\end{theorem}

\begin{proof}
As $ \norm{\RR}_{\mathcal L(H\times H)}\le1
$ and $|\alpha|<1$, the Neumann series gives
$
 (I-\alpha\RR)^{-1}
 =
 \sum_{m=0}^{\infty}\alpha^m\RR^m,
$
and therefore
$
 \norm{(I-\alpha\RR)^{-1}}_{\mathcal L(H\times H)}
 \le
 \frac1{1-|\alpha|}.
$
Taking norm on equation \eqref{eq:operator-iter-short} then yields \eqref{eq:energy-contraction}.
The remaining estimates follow directly from \eqref{eq:energy-id} with an application of \eqref{eq:energy-contraction}.
\end{proof}

\begin{remark}
The operator $\RR$ is not essential for this proof. From \eqref{eq:energy-id}, $\norm{Z^k}\le\norm{X^k}$, while \eqref{eq:error-coupling} gives $X^k=\alpha(Z^k-Z^{k-1})$. Hence
$\norm{X^k}\le |\alpha|(\norm{X^k}+\norm{X^{k-1}})$ directly. We retain $\RR$ because its exact modal representation reveals information that the norm estimate discards.
\end{remark}

\section{Modal analysis}\label{section3}
The energy proof gives a simple uniform estimate but does not describe the individual spatial
frequencies. We exploit the Dirichlet Laplacian eigenbasis to reduce the error equations to independent $2\times 2$ modal systems and derive their exact endpoint maps and iteration factors. 
Let $\{(\lambda_j,\phi_j)\}_{j\ge1}$ be the Dirichlet eigenpairs of the Laplacian,
\begin{equation}
 -\Delta\phi_j=\lambda_j\phi_j,
 \qquad
 0<\lambda_1\le\lambda_2\le\cdots,
 \qquad
 \norm{\phi_j}=1,
 \label{eq:laplace-eigs}
\end{equation}
with $\{\phi_j\}$ orthonormal in $L^2(\Omega)$. Define
$
 \ell_j:=\nu\lambda_j.
$
Expanding the errors in the eigenbasis,
$
 e^k(t)=\sum_j E_j^k(t)\phi_j,
 r^k(t)=\sum_j R_j^k(t)\phi_j,
$
and substituting these expansions into the homogeneous error system,
orthogonality of $\{\phi_j\}_{j\ge1}$ gives, for each mode $j$,
\begin{equation}
 \frac d{dt}
 \binom{E_j}{R_j}
 =
 H_j
 \binom{E_j}{R_j},
 \qquad
 H_j=
 \begin{pmatrix}
 -\ell_j&-\beta\\
 -\beta&\ell_j
 \end{pmatrix}.
 \label{eq:Hj-short}
\end{equation}
To solve the modal system \eqref{eq:Hj-short} explicitly, we set
$
 \omega_j=\sqrt{(\ell_j^2+\beta^2)},
 s_j=\frac{\sinh(\omega_jT)}{\omega_j},
 d_j=\beta s_j,
 D_j=\cosh(\omega_jT)+\ell_j s_j, \text{and}\;
 a_j=\cosh(\omega_jT)-\ell_j s_j.
$
Since $H_j^2=\omega_j^2I$, we have 
$
 e^{TH_j}=\cosh(\omega_jT)I+s_jH_j.
$
Therefore the solution of the $j-$th modal ODE at $T$ is
\begin{equation}
 \binom{E_j(T)}{R_j(T)}
 =
 \begin{pmatrix}
 a_j&-d_j\\
 -d_j&D_j
 \end{pmatrix}
 \binom{E_j(0)}{R_j(0)}.
 \label{eq:full-propagator}
\end{equation}
The data relevant to the optimality problem are $E_j(0)$ and $R_j(T)$, not
$E_j(0)$ and $R_j(0)$.  We therefore eliminate $R_j(0)$.  The second row of
\eqref{eq:full-propagator} gives
\begin{equation}
 R_j(0)
 =
 \frac{d_j}{D_j}E_j(0)
 +
 \frac1{D_j}R_j(T).
 \label{eq:R0-elim}
\end{equation}
Since $\operatorname{tr}H_j=0$,
$
 \det(e^{TH_j})=1,
$
and hence
$
 a_jD_j-d_j^2=1.
$ Using this and 
Substituting \eqref{eq:R0-elim} into the first row of
\eqref{eq:full-propagator} we have 
\begin{equation}
 E_j(T)
 =
 \frac1{D_j}E_j(0)
 -
 \frac{d_j}{D_j}R_j(T).
 \label{eq:ET-elim}
\end{equation}
Thus from \eqref{eq:R0-elim} and \eqref{eq:ET-elim} the exact modal endpoint map is
\begin{equation}
 \binom{E_j(T)}{R_j(0)}
 =
 \RR_j
 \binom{E_j(0)}{R_j(T)},
 \qquad
 \RR_j
 =
 \frac1{D_j}
 \begin{pmatrix}
 1&-d_j\\
 d_j&1
 \end{pmatrix}.
 \label{eq:Rj}
\end{equation}
Since $D_j>0$, this also shows unique solvability of the mixed modal
two-point problem with data prescribed at opposite temporal endpoints.

The endpoint map has a simple geometric structure. Indeed,
$
\mathscr R_j
=
\frac1{D_j}
\begin{pmatrix}
1&-d_j\\
d_j&1
\end{pmatrix}
=
\rho_j Q_j,
$
where
$
\rho_j
=
\frac{\sqrt{1+d_j^2}}{D_j},
Q_j
=
\frac1{\sqrt{1+d_j^2}}
\begin{pmatrix}
1&-d_j\\
d_j&1
\end{pmatrix}.
$
Since $Q_j^\top Q_j=I$ and $\det Q_j=1$, $Q_j$ is a planar
rotation. Thus one homogeneous forward--backward solve rotates the modal
state--adjoint endpoint pair and scales its Euclidean length by $\rho_j$.
Moreover,
$
D_j^2-(1+d_j^2)
=
2\ell_j s_jD_j>0.
$
Hence
$
0<\rho_j<1.
$
The eigenvalues of $\mathscr R_j$ are
$
\mu_{j,\pm}
=
\frac{1\pm i d_j}{D_j},
\text{with}\;
|\mu_{j,\pm}|=\rho_j.
$
Thus the argument of $\mu_{j,\pm}$ describes the state--adjoint mixing,
while its modulus gives the damping of the corresponding endpoint mode.

\subsection{Modal ParaDiag convergence}

For the $j$th spatial mode, define the incoming and outgoing endpoint
vectors
$
x_j^k:=
(E_j^k(0), R_j^k(T))^{\top},
z_j^k:=
(E_j^k(T), R_j^k(0))^{\top}.
$
The endpoint map derived above gives
$
z_j^k=\mathscr R_jx_j^k.
$
On the other hand, the two ParaDiag coupling conditions combine into
$
x_j^k
=
\alpha\left(z_j^k-z_j^{k-1}\right).
$
Consequently,
$
(I-\alpha\mathscr R_j)x_j^k
=
-\alpha\mathscr R_jx_j^{k-1},
$
and therefore
\[
x_j^k=G_jx_j^{k-1},
\qquad
G_j:=
-\alpha
(I-\alpha\mathscr R_j)^{-1}\mathscr R_j.
\]
Thus $G_j$ is the modal ParaDiag iteration matrix.
Since
$
\mu_{j,\pm}
$
are the eigenvalues of $\mathscr R_j$, and $G_j$ is the rational function
$
G_j=f_r(\mathscr R_j),
\text{with}\;
f_r(z)=-\frac{\alpha z}{1-\alpha z},
$
its eigenvalues are
$
g_{j,\pm}
=
-\frac{\alpha\mu_{j,\pm}}
{1-\alpha\mu_{j,\pm}}
=
-\frac{\alpha(1\pm id_j)}
{D_j-\alpha(1\pm id_j)}.
$
Hence the modal convergence factor is
$
q_j(\alpha):=\rho(G_j)
=
\frac{
|\alpha|\sqrt{1+d_j^2}
}{
\sqrt{(D_j-\alpha)^2+\alpha^2d_j^2}
}.
$
For real $\alpha$,
$
q_j(\alpha)<1
\Longleftrightarrow
\alpha<\frac{D_j}{2}.
$
At the continuous modal level, every negative real $\alpha$ is
contractive. Among these choices, $\alpha=-1$ is particularly relevant,
since it is consistent with the discrete skew-circulant constructions
considered in \cite{Bouillon2024}.
The energy estimate is therefore sufficient but not sharp. It uses only
the nonexpansiveness of the endpoint map and a triangle inequality,
whereas the exact modal factor retains the rotation contained in
$\mathscr R_j=\rho_jQ_j$.

\begin{theorem}
\label{thm:full-pde-factor}
For 
$
q_{\alpha}
:=
\sup_{j\ge1} q_j(\alpha),
$
the endpoint iteration satisfies
$
\|X^k\|_\times
\le
q_{\alpha}\,
\|X^{k-1}\|_\times.
$
If
$
q_{\alpha}<1,
$
the continuous two-sided ParaDiag iteration converges
geometrically.
\end{theorem}
\begin{proof}
By the modal expansion introduced above,
$
X^k=\sum_{j\ge1}x_j^k\phi_j,
$
and Parseval's identity yields
$
\|X^k\|_\times^2
=
\sum_{j\ge1}\|x_j^k\|_2^2.
$
Since
$
x_j^k=G_jx_j^{k-1},
$
and $G_j$ is normal,
$
\|G_j\|_2=\rho(G_j)=q_j(\alpha).
$
Therefore
\begin{align*}
\|X^k\|_\times^2
&=
\sum_{j\ge1}\|G_jx_j^{k-1}\|_2^2
\le
\sum_{j\ge1}
q_j(\alpha)^2\|x_j^{k-1}\|_2^2
\le
q_{\alpha}^2
\sum_{j\ge1}\|x_j^{k-1}\|_2^2
=
q_{\alpha}^2
\|X^{k-1}\|_\times^2.
\end{align*}
Taking square roots gives the result.
\end{proof}

The exact convergence factor also explains the parameter dependence. 
The exact modal factor also clarifies which spatial frequencies govern
the iteration.  For fixed $T>0$ and $\beta>0$, a straightforward but lengthy
asymptotic calculation as
$\lambda_j\to\infty$ yields,
$
\omega_j
=
\nu\lambda_j
+
\frac{\beta^2}{2\nu\lambda_j}
+
O(\lambda_j^{-3}),
$
and
$
\frac{d_j}{D_j}
=
\frac{\beta}{2\nu\lambda_j}
+
O(\lambda_j^{-2}),
D_j^{-1}=O(e^{-\nu\lambda_jT}).
$
Hence,
$
q_j(\alpha)
=
\frac{|\alpha|\beta}{2\nu\lambda_j}
+
O(\lambda_j^{-2}),
$
so the high spatial frequencies are rapidly damped and the convergence
of the full iteration is governed by the low-frequency modes.

A second informative regime is weak control regularization,
$\gamma\to0$, equivalently $\beta=\gamma^{-1/2}\to\infty$.  Then we have 
$
D_j^{-1}\to0,
\frac{d_j}{D_j}\to1,
$
and hence
$
\mathscr R_j
\to
\begin{pmatrix}
0&-1\\
1&0
\end{pmatrix},
\rho_j\to1.
$
Thus the endpoint propagation becomes asymptotically norm preserving.
Nevertheless, dividing the exact modal factor by $D_j$ and using the
above limits gives
$
q_j(\alpha)
\longrightarrow
\frac{|\alpha|}{\sqrt{1+\alpha^2}}
<1.
$
Thus the two-sided correction remains contractive even in the
strongly coupled, weakly regularized control regime.

\begin{figure}[t]
    \centering
    \begin{subfigure}[t]{0.48\textwidth}
        \centering
        \includegraphics[width=\textwidth]{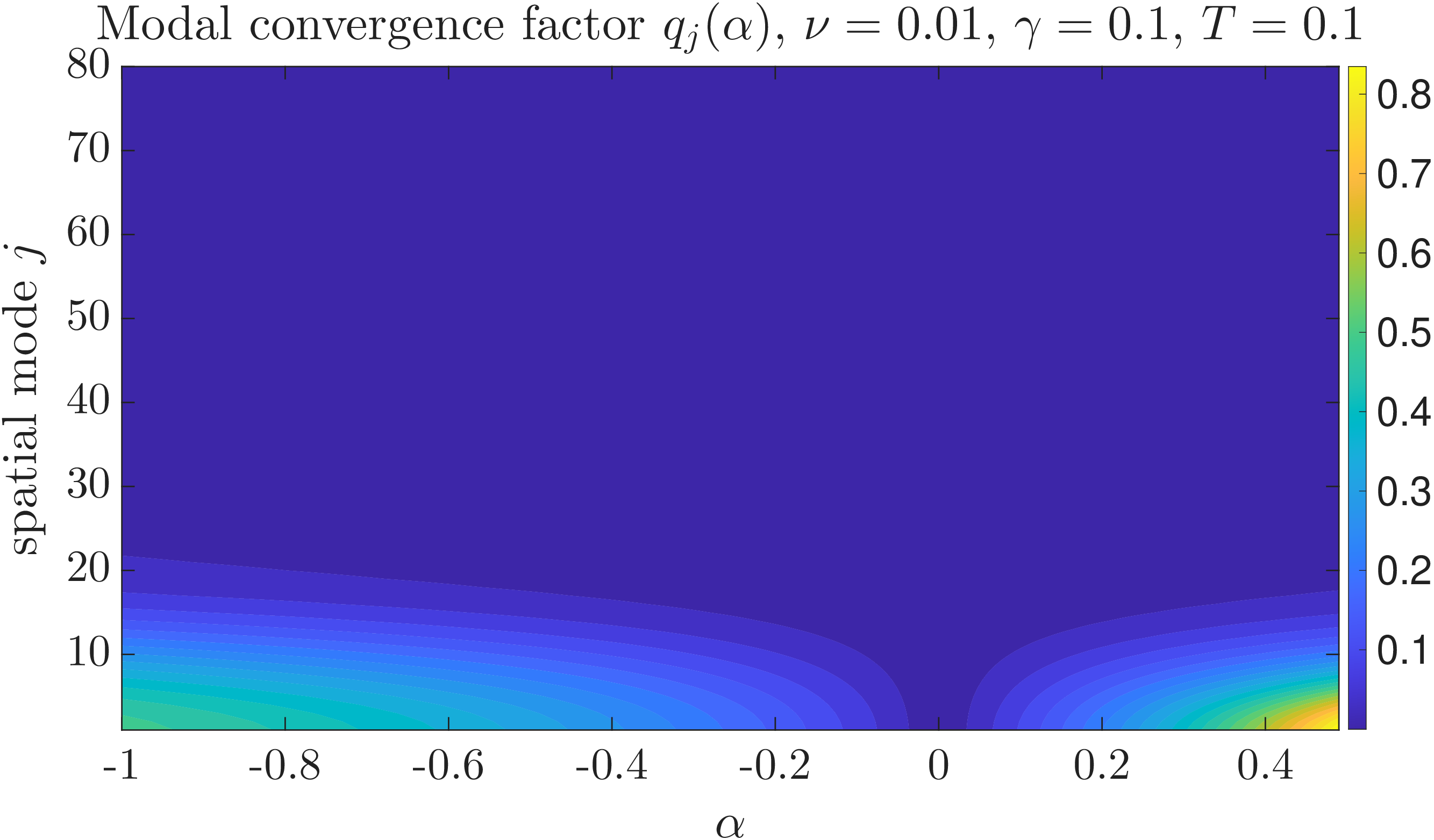}
        \label{fig:modal-alpha}
    \end{subfigure}
    \hfill
    \begin{subfigure}[t]{0.48\textwidth}
        \centering
        \includegraphics[width=\textwidth]{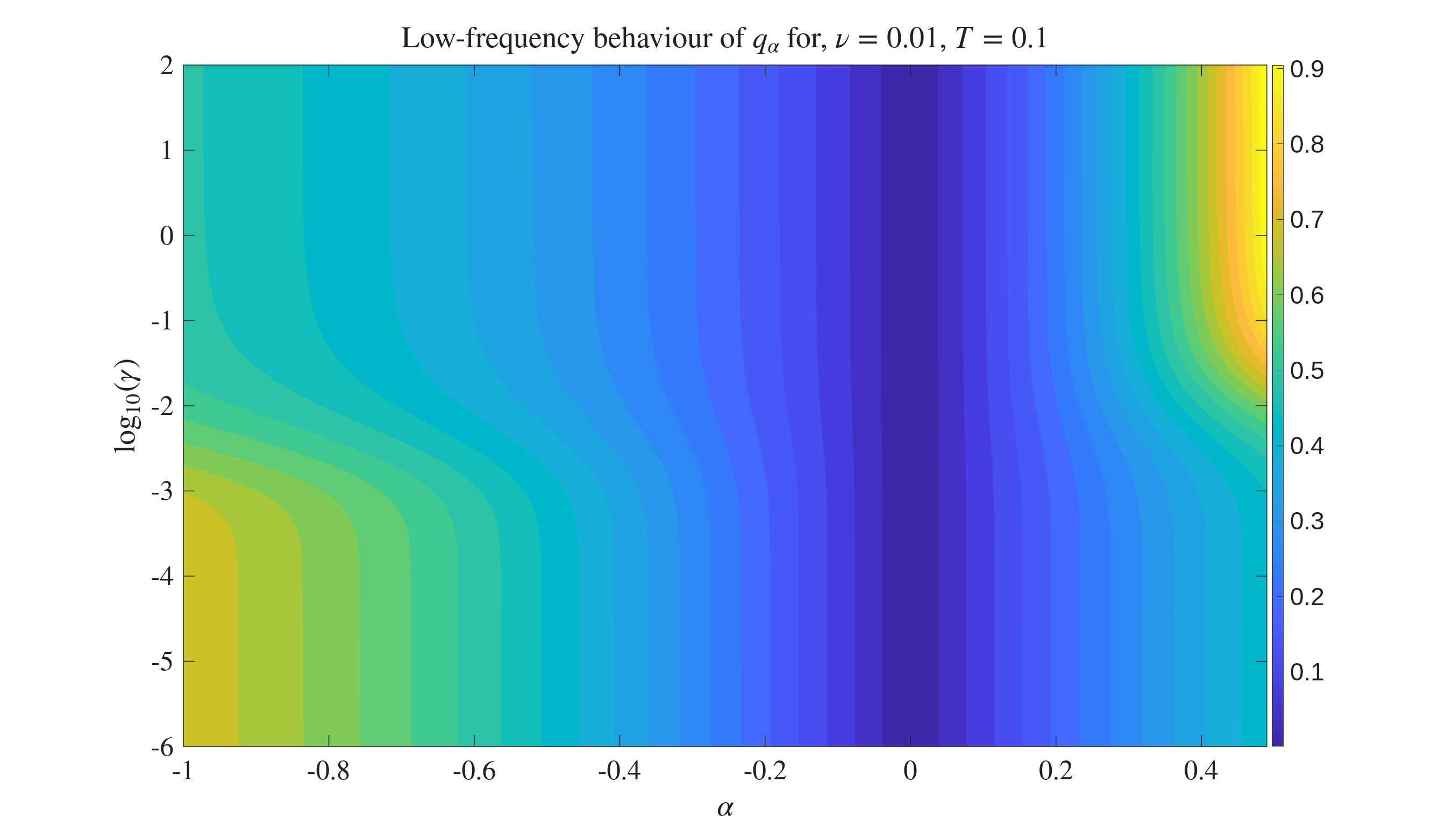}
        \label{fig:gamma-alpha}
    \end{subfigure}

    \vspace{0.8em}

    \begin{subfigure}[t]{0.48\textwidth}
        \centering
        \includegraphics[width=\textwidth]{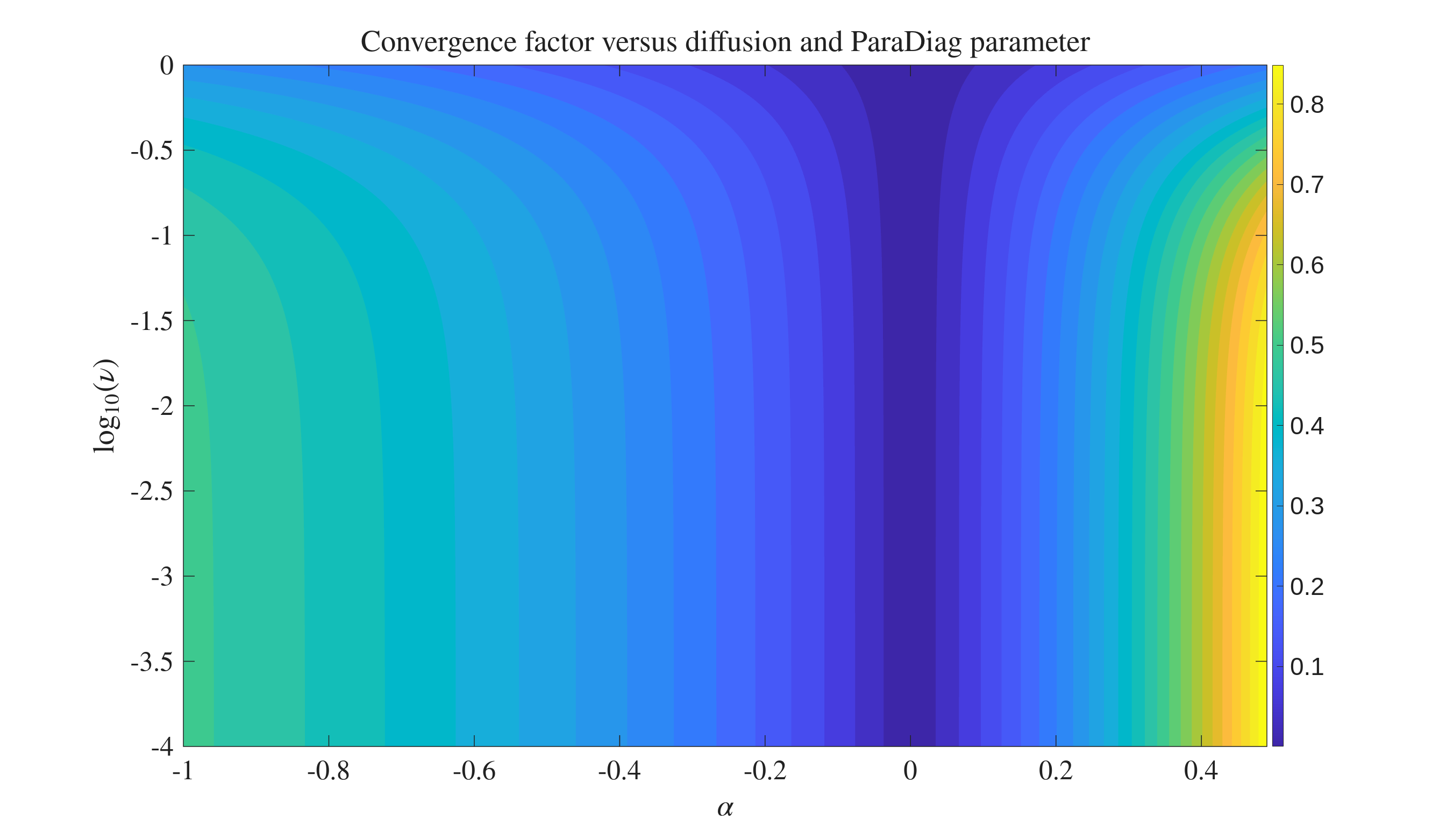}
        \label{fig:diffusion-alpha}
    \end{subfigure}
    \hfill
    \begin{subfigure}[t]{0.48\textwidth}
        \centering
        \includegraphics[width=\textwidth]{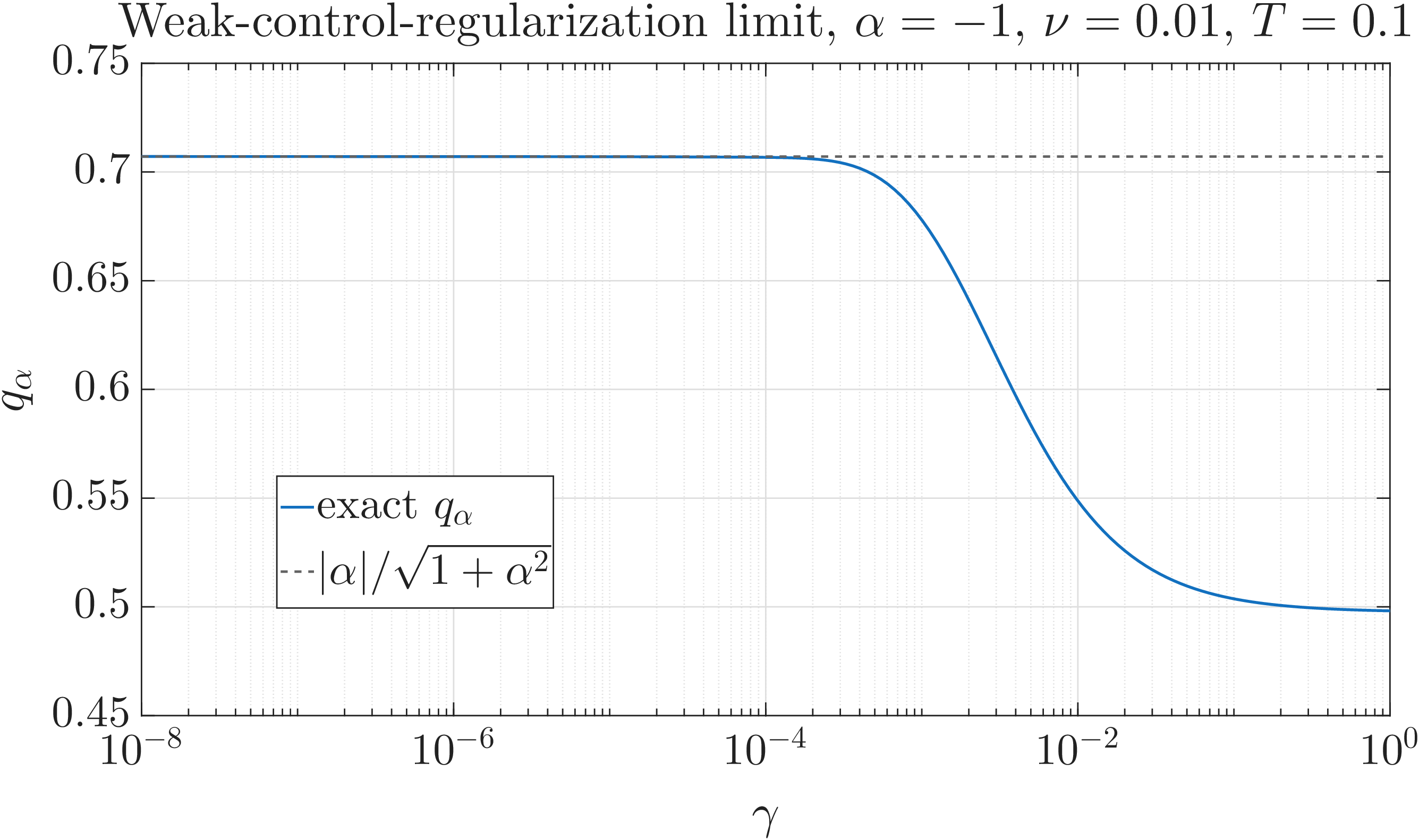}
        \label{fig:gamma-limit}
    \end{subfigure}
\caption{Numerical behavior of the exact continuous modal convergence
    factor on $\Omega=(0,1)$, using the exact Dirichlet spectrum
    $\lambda_j=(j\pi)^2$. Unless varied in the corresponding panel,
    $\nu=10^{-2}$, $\gamma=10^{-1}$, and $T=10^{-1}$; the convergence
    factor is approximated using the first $80$ spatial modes.}
    \label{fig:modal-numerics}
\end{figure}

Below we plot the exact modal convergence factor for various
parameter. Unless varied explicitly, we take
$
\nu=10^{-2},
\gamma=10^{-1},
T=10^{-1},
$
on $\Omega=(0,1)$, for which the Dirichlet eigenvalues are
$\lambda_j=(j\pi)^2$.
The top-left plot of Figure~\ref{fig:modal-numerics} shows the dependence of the modal
convergence factor on the parameter $\alpha$ and the spatial
mode $j$. The factor decreases rapidly as $j$ increases, in agreement
with the high-frequency asymptotic estimate.
The top-right plot of Figure~\ref{fig:modal-numerics} displays the dependence of the first
spatial mode on $\alpha$ and the control regularization parameter
$\gamma$. 
The bottom-left plot of Figure~\ref{fig:modal-numerics} shows the dependence of the 
convergence factor, computed from the first $80$ spatial modes, on the
diffusion coefficient $\nu$ and the ParaDiag parameter $\alpha$.
Increasing $\nu$ reduces the worst modal factor.
Finally, the bottom-right plot of Figure~\ref{fig:modal-numerics} provides a direct verification
of the weak-control-regularization asymptotic behavior.

\section{Semilinear extension}\label{section4}
In this section we show that the
same two-sided head–tail/tail–head iteration converges for a semilinear parabolic optimal control
problem under a natural incremental lower-coercivity assumption.
Consider the distributed optimal control problem
\begin{equation}
\min_{y,u}
J(y,u)
=
\frac12\int_0^T \|y(t)-y_d(t)\|^2\,dt
+
\frac{\gamma}{2}\int_0^T \|u(t)\|^2\,dt,
\qquad \gamma>0,
\label{eq:nl-objective}
\end{equation}
subject to
\begin{align}
y_t-\nu\Delta y+g(y)&=u+f,
\qquad 0<t<T, \qquad
y(0)=y_0.
\label{eq:nl-state-ic}
\end{align}
Then the first-order optimality system after scaling is
\begin{equation}
 y_t-\nu\Delta y+g(y)+\beta q=f,
 \qquad
 -q_t-\nu\Delta q+g'(y)q-\beta y=-\beta y_d,
 \label{eq:semi-system}
\end{equation}
with homogeneous Dirichlet boundary conditions, $y(0)=y_0$, $q(T)=0$.
Given a previous waveform $(y^{k-1},q^{k-1})$, the $k-$th nonlinear ParaDiag
iterate is defined by solving
\begin{align}
y_t^k-\nu\Delta y^k+g(y^k)+\beta q^k = f,\quad 
-q_t^k -\nu\Delta q^k+g'(y^k)q^k-\beta y^k = -\beta y_d,
\label{eq:nl-iter-adjoint}
\end{align}
together with the same two-sided conditions \eqref{eq:couple-y}--\eqref{eq:couple-q}. For the error iterates 
$
 e^k=y^k-y,
 r^k=q^k-q,
$
we have the following error equations 
\begin{align}
 e_t^k-\nu\Delta e^k+[g(y^k)-g(y)]+\beta r^k=0,\quad 
 -r_t^k-\nu\Delta r^k+[g'(y^k)q^k-g'(y)q]-\beta e^k=0.
 \label{eq:semi-errors-short}
\end{align}
For two state--adjoint pairs
$(y_1,q_1)$ and $(y_2,q_2)$ belonging to the solution class containing
the exact solution and all ParaDiag iterates, define
\begin{equation}
 \mathcal N[y_1,q_1;y_2,q_2]
 :=
 (g(y_1)-g(y_2),y_1-y_2)
 +(g'(y_1)q_1-g'(y_2)q_2,q_1-q_2).
 \label{eq:N-short}
\end{equation}
We assume that the nonlinear terms above are well defined and that, for
some $ 0\le\kappa<\nu\lambda_1$, 
\begin{equation}
 \mathcal N[y_1,q_1;y_2,q_2]
 \ge
 -\kappa
 \left(
 \norm{y_1-y_2}^2+\norm{q_1-q_2}^2
 \right),
 \label{eq:semi-assump-short}
\end{equation}
where $\lambda_1>0$ be the first Dirichlet eigenvalue of $-\Delta$, so that Poincar\'e's inequality gives
\[
 \norm{v}^2\le \lambda_1^{-1}\norm{\nabla v}^2,
 \qquad
 v\in H_0^1(\Omega).
\]
Thus the nonlinear state--adjoint contribution is allowed to have a
controlled negative part, provided it is dominated by the coercivity of
the diffusion term.

\begin{theorem}[Semilinear energy convergence]
Assume the semilinear waveform problems are well posed in a class on which \eqref{eq:semi-assump-short} holds. If $|\alpha|<1/2$, then, 
\begin{equation}
 \prodnorm{X^k}
 \le
 \frac{|\alpha|}{1-|\alpha|}
 \prodnorm{X^{k-1}},
 \qquad
 \prodnorm{Z^k}\le\prodnorm{X^k},
 \label{eq:semi-conv-short}
\end{equation}
and
\begin{equation}
 2\nu\theta
 \int_0^T\!
 \left(
 \norm{\nabla e^k}^2+\norm{\nabla r^k}^2
 \right)\,dt
 \le
 \prodnorm{X^k}^2,
 \qquad
 \theta=1-\frac{\kappa}{\nu\lambda_1}>0.
 \label{eq:semi-energy-short}
\end{equation}
\end{theorem}

\begin{proof}
Testing the two equations in \eqref{eq:semi-errors-short} by $e^k$ and $r^k$, integrating by parts, and adding gives
\[
 \frac12\frac d{dt}
 \left(
 \norm{e^k}^2-\norm{r^k}^2
 \right)
 +
 \nu\norm{\nabla e^k}^2
 +
 \nu\norm{\nabla r^k}^2
 +
 \mathcal N[y^k,q^k;y,q]
 =0.
\]
By \eqref{eq:semi-assump-short} and Poincar\'e's inequality,
$
 \kappa\norm{v}^2
 \le
 \frac{\kappa}{\lambda_1}\norm{\nabla v}^2,
$
we obtain 
\[
 \frac12\frac d{dt}
 \left(
 \norm{e^k}^2-\norm{r^k}^2
 \right)
 +
 \nu\theta
 \left(
 \norm{\nabla e^k}^2+\norm{\nabla r^k}^2
 \right)
 \le0.
\]
Integrating over $(0,T)$ gives
\[
\|Z^k\|_\times^2
+
2\nu\theta
\int_0^T
\left(
\|\nabla e^k\|^2+\|\nabla r^k\|^2
\right)\,dt
\le
\|X^k\|_\times^2.
\]
Hence, 
$
 \prodnorm{Z^k}\le\prodnorm{X^k}.
$
Combining this with
$
X^k=\alpha(Z^k-Z^{k-1})
$
gives \eqref{eq:semi-conv-short}. The integrated energy estimate then yields \eqref{eq:semi-energy-short}.
\end{proof}

\section{Extension to a terminal tracking cost}\label{section5}
\label{sec:terminal-tracking}

We now consider a linear-quadratic problem in which the state is also
tracked at the final time.  This changes only the terminal condition of the
adjoint, but it has an interesting effect on the two-sided ParaDiag
iteration.
Let
\begin{equation}
\min_{y,u}\;
J(y,u)
:=
\frac12\int_0^T \|y-y_d\|^2\,dt
+\frac{\gamma}{2}\int_0^T \|u\|^2\,dt
+\frac{\sigma}{2}\|y(T)-y_T\|^2,
\qquad \sigma\ge0,
\label{eq:terminal-cost}
\end{equation}
subject to
\begin{equation}
y_t-\nu\Delta y=u+f,
\qquad
y|_{\partial\Omega}=0,
\qquad
y(0)=y_0.
\label{eq:terminal-state}
\end{equation}
The additional term in \eqref{eq:terminal-cost} penalizes the mismatch
between the terminal state and a desired terminal target $y_T$.
As earlier the first-order optimality system after scaling $
q=\frac{p}{\sqrt{\gamma}},
\beta=\gamma^{-1/2},
\delta:=\frac{\sigma}{\sqrt{\gamma}},
$ become
\begin{align}
y_t-\nu\Delta y+\beta q &= f,
\label{eq:terminal-scaled-state}\\
-q_t-\nu\Delta q-\beta y &= -\beta y_d,
\label{eq:terminal-scaled-adjoint}\\
y(0)&=y_0,
\qquad
q(T)=\delta\bigl(y(T)-y_T\bigr).
\label{eq:terminal-scaled-endpoints}
\end{align}

For the two-sided iteration,
the state coupling is kept unchanged, i.e., we keep \eqref{eq:couple-y}.
For the adjoint, we use
\begin{equation}
q^k(T)-\delta\bigl(y^k(T)-y_T\bigr)
=
\alpha\bigl(q^k(0)-q^{k-1}(0)\bigr).
\label{eq:terminal-adjoint-coupling}
\end{equation}
If the iteration converges, the right-hand side tends to zero and
\eqref{eq:terminal-adjoint-coupling} recovers exactly the physical terminal
condition in \eqref{eq:terminal-scaled-endpoints}.
Let
$
e^k=y^k-y,
r^k=q^k-q.
$
The interior error equations are unchanged.
The endpoint conditions are
\begin{align}
e^k(0)
&=
\alpha\bigl(e^k(T)-e^{k-1}(T)\bigr),
\label{eq:terminal-error-head}\\
r^k(T)-\delta e^k(T)
&=
\alpha\bigl(r^k(0)-r^{k-1}(0)\bigr).
\label{eq:terminal-error-tail}
\end{align}

Now, expand the errors in the Dirichlet eigenbasis as in the preceding section.
For the $j$th mode, keep the same actual endpoint vectors
$
x_j^k, 
z_j^k.
$
The interior modal equations are unchanged, and hence the endpoint
propagation derived previously remains
\begin{equation}
z_j^k=\mathscr R_j x_j^k,
\qquad
\mathscr R_j
=
\frac1{D_j}
\begin{pmatrix}
1&-d_j\\
d_j&1
\end{pmatrix}.
\label{eq:terminal-old-endpoint-map}
\end{equation}
Terminal tracking changes only the temporal coupling.
Indeed, the first condition in
\eqref{eq:terminal-error-head}--\eqref{eq:terminal-error-tail} gives
\[
E_j^k(0)
=
\alpha E_j^k(T)-\alpha E_j^{k-1}(T),
\]
while the second gives
\[
R_j^k(T)
=
\delta E_j^k(T)
+\alpha R_j^k(0)
-\alpha R_j^{k-1}(0).
\]
Putting these two relations together yields
\begin{equation}
x_j^k
=
B_\delta z_j^k-\alpha z_j^{k-1},
\qquad
B_\delta
:=
\begin{pmatrix}
\alpha&0\\
\delta&\alpha
\end{pmatrix}.
\label{eq:Bdelta}
\end{equation}
Thus the scalar coupling $\alpha I$ of the problem without terminal
tracking is replaced by the lower triangular matrix $B_\delta$.  Notice
that $B_0=\alpha I$, so \eqref{eq:Bdelta} reduces to the previous
two-sided iteration when $\sigma=0$.
Using \eqref{eq:terminal-old-endpoint-map} in \eqref{eq:Bdelta}, we obtain
$
x_j^k
=
B_\delta\mathscr R_jx_j^k
-\alpha\mathscr R_jx_j^{k-1},
$
and hence
\begin{equation}
(I-B_\delta\mathscr R_j)x_j^k
=
-\alpha\mathscr R_jx_j^{k-1}.
\label{eq:terminal-modal-implicit}
\end{equation}
Therefore we obtain 
\begin{equation}
x_j^k
=
G_{j,\delta}x_j^{k-1},
\qquad
G_{j,\delta}
:=
-\alpha
(I-B_\delta\mathscr R_j)^{-1}\mathscr R_j.
\label{eq:terminal-G}
\end{equation}
A direct calculation yields the mode-wise spectral radius of the ParaDiag iteration matrix  
\begin{equation}
q_{j,\delta}(\alpha)
:=
\rho(G_{j,\delta})
=
\frac{
|\alpha|\sqrt{1+d_j^2}
}{
\sqrt{
(D_j-\alpha)^2+\alpha^2d_j^2+\delta d_jD_j
}
}.
\label{eq:terminal-factor}
\end{equation}
The convergence condition follows immediately from
\eqref{eq:terminal-factor}.  Indeed,
$
q_{j,\delta}(\alpha)<1
\Longleftrightarrow
\alpha<\frac{D_j+\delta d_j}{2}.
$
For $\delta>0$, the terminal tracking term contributes the additional
positive quantity $\delta d_jD_j$ to the denominator.  Hence, for fixed
$j$ and $\alpha$,
$
q_{j,\delta}(\alpha)<q_{j,0}(\alpha) = q_{j}(\alpha).
$
Thus terminal tracking decreases the modal spectral radius.

\section{Conclusion}

The two-sided ParaDiag formulation naturally couples the state and adjoint through opposite temporal conditions. The continuous energy analysis gives a uniform convergence result, while the modal analysis provides a sharper description of the iteration. The numerical results confirm that the slow behavior is concentrated in the low spatial modes and that the method remains robust in the weakly regularized regime. The same mechanism also extends to the semilinear problem and to a terminal tracking cost.

\bibliographystyle{amsplain}
\bibliography{paradiag_ocp_references}

\end{document}